\documentclass[11pt,a4paper,leqno]{article}
\usepackage[T1]{fontenc}
\usepackage{lmodern}
\usepackage{microtype}
\usepackage[a4paper,left=30mm,right=25mm,top=25mm,textheight=245mm]{geometry}
\usepackage{amsmath,amssymb,amsthm}
\usepackage{enumerate}
\usepackage[authoryear,round]{natbib}
\usepackage[hidelinks]{hyperref}
\hypersetup{
  pdftitle={Latent Bivariate Laws from Pairwise Min--Max: Identification and Reconstruction},
  pdfauthor={Alexandru Hlibiciuc; Alexei Leahu},
  pdfsubject={Identification and reconstruction from pairwise minimum and maximum observations},
  pdfkeywords={pairwise min-max, latent bivariate law, identified set, exchangeability, independence, partial identification}
}
\numberwithin{equation}{section}
\theoremstyle{plain}
\newtheorem{theorem}{Theorem}[section]
\newtheorem{lemma}{Lemma}[section]
\newtheorem{corollary}{Corollary}[section]
\newtheorem{proposition}{Proposition}[section]
\theoremstyle{definition}
\newtheorem{remark}{Remark}[section]

\newtheorem{definition}{Definition}[section]
\newtheorem{example}{Example}[section]
\newenvironment{keywords}{\par\small\noindent\textbf{Keywords:}\ }{\par}
\newenvironment{ams}{\par\small\noindent\textbf{MSC 2020:}\ }{\par}
\newenvironment{acknowledgments}{\section*{ACKNOWLEDGMENTS}}{}
\newcommand{\R}{\mathbb R}
\newcommand{\1}{\mathbf 1}

\makeatletter
\renewcommand\section{\@startsection{section}{1}{\z@}%
  {-3.5ex\@plus-1ex\@minus-.2ex}{2.3ex\@plus.2ex}%
  {\normalfont\Large\bfseries\raggedright\hyphenpenalty=10000\relax}}
\makeatother
\title{Latent Bivariate Laws from Pairwise Min--Max:\\ Identification and Reconstruction}
\author{Alexandru Hlibiciuc\thanks{Independent researcher, Aachen, Germany.
Email: \href{mailto:hlibiciuc@gmail.com}{hlibiciuc@gmail.com}.
ORCID: \href{https://orcid.org/0000-0003-0747-3460}{0000-0003-0747-3460}.
Corresponding author.}
\and Alexei Leahu\thanks{Technical University of Moldova, Chi\c{s}in\u{a}u,
Republic of Moldova.
Email: \href{mailto:alexe.leahu@gmail.com}{alexe.leahu@gmail.com}.
ORCID: \href{https://orcid.org/0000-0002-1670-0111}{0000-0002-1670-0111}.}}
\date{}

\begin{document}
\maketitle
\begin{abstract}
We characterize all joint laws of a labeled pair that give the same distribution of its minimum and maximum. We determine when independent variables can generate this joint distribution and recover their marginal distributions up to interchange. When only the separate distributions of the extrema are known, we describe all independent reconstructions, including cases with atoms. We also give finite-sample error bounds. Every failure of compatibility with independence can be detected by a partition into at most four consecutive intervals. This yields a consistent test based on conditional matching.
\end{abstract}

\begin{keywords}
pairwise min--max; latent bivariate law; identified set; exchangeability; independence; partial identification.
\end{keywords}

\begin{ams}
60E05, 62H05, 62G30.
\end{ams}

\section{INTRODUCTION}\label{sec:intro}

Suppose that we observe the minimum \(W=X\wedge Y\) and the maximum \(Z=X\vee Y\) of a pair \((X,Y)\), but do not know which value belongs to which variable. What does the joint law \(K\) of \((W,Z)\) tell us about the joint law \(H\) of \((X,Y)\)?

The law \(K\) determines the symmetrized law \(H_s\) and hence the distribution of every symmetric statistic. What remains unknown is the conditional probability that \(X=w\) when we observe \(w<z\). At a tie there is no choice.

Can independent variables give the observed law \(K\)? Even if they can, the actual pair may be dependent. Write \(F_W,F_Z\) for the distribution functions (cdfs) of the extrema and put \(M=(F_W+F_Z)/2\). An independent representative exists exactly when \(M(x)M(y)-H_s(x,y)=A(x)A(y)\) for some real function \(A\). Its marginal cdfs \(M\pm A\) are then unique up to interchange. Under independence, \(F_W,F_Z\) alone give an unordered pair of cdf values at each threshold. We characterize all assignments of these values that give two cdfs, including when the distributions have jumps.

In competing risks one typically observes the first failure and its cause \citep{berman1963,Tsiatis1975}. Here we observe both times without their labels. For related identifiability questions in load sharing see \citet{DeshpandeDewanNaikNimbalkar2010}. \citet[Section~2]{CwikEtAl1982} obtain the symmetrized law by interchanging labels at random. \citet{BromekKowalczyk1986} study inference from unordered pairs, and \citet{ArnoldMolchanovZiegel2020} give the exchangeable reconstruction. For anonymous bids, \citet{Lamy2012} recovers marginal cdf values as polynomial roots. \citet{DumitrescuHarcourt2022} derive the quadratic roots for pairs and study estimation where the cdfs are separated.

We show that every failure of compatibility with independence is visible in some table with at most four consecutive bins. Section~\ref{sec:stat} uses this fact to construct a consistent test. Section~\ref{sec:finite-labels} considers \(n\) unlabeled vectors.

\section{WHAT THE MIN--MAX OBSERVATION PRESERVES}\label{sec:prelim}

Let \(H=\mathcal L(X,Y)\) and \(K=\mathcal L(W,Z)\). We use the same letters for their joint cdfs and write \(F_X,F_Y,F_W,F_Z\) for the marginal cdfs. Put \(M=(F_W+F_Z)/2\), \(\overline F=1-F\) and \(x_+=\max\{x,0\}\). Atoms, singular laws, degeneracy and ties are allowed. Since \(W\le Z\), the law \(K\) is supported on \(\mathcal W=\{(w,z)\in\R^2:w\le z\}\). For \(w>z\) the restriction on \(W\) is redundant. For \(w\le z\) the two possible labeled rectangles intersect in \(\{Z\le w\}\). Thus
\begin{align}
K(w,z)&=K(z,z), && w>z,\label{eq:K-extension}\\
K(w,z)&=H(w,z)+H(z,w)-H(w,w), && w\le z.\label{eq:WZcdf}
\end{align}
In particular, for each threshold \(t\),
\begin{equation}\label{eq:sum-invariant}
F_Z(t)=H(t,t),\qquad
F_X(t)+F_Y(t)=F_W(t)+F_Z(t)=2M(t).
\end{equation}

Write \(H^\top=\mathcal L(Y,X)\) and \(H^{\rm sym}=(H+H^\top)/2\). The observation map \(\mathcal T\) sends \(H\) to \(K\). Each member of the identified set \(\mathcal T^{-1}(K)\) is a \emph{representative} of \(K\). It is \emph{independent} if it is a product law and \emph{exchangeable} if \(H=H^\top\).

\begin{proposition}[Symmetrization]\label{prop:exchangeable-center}
The unique exchangeable representative \(H_s\) satisfies, for Borel \(B\subset\R^2\) and \(w\le z\),
\begin{align}
H_s(B)&=\int_{\mathcal W}
\frac{\1_B(w,z)+\1_B(z,w)}2\,K(dw,dz),\label{eq:sym-measure}\\
H_s(w,z)&=\frac{K(w,z)+K(w,w)}2,\label{eq:Hs-wedge}
\end{align}
and both its marginals equal \(M\). For every labeled law \(H\),
\begin{equation}\label{eq:sym-equivalence}
\mathcal T(H)=K
\quad\Longleftrightarrow\quad
H^{\rm sym}=H_s.
\end{equation}
\end{proposition}

\begin{proof}
Assign the two observed values to the labels by a fair coin toss. This gives \eqref{eq:sym-measure}, counts each tie once and leaves the ordered values unchanged. Averaging the two indicators of a lower rectangle gives \eqref{eq:Hs-wedge}, and each marginal equals \(M\). If \(\mathcal T(H)=K\), a fair random interchange of the labels gives both \(H^{\rm sym}\) and the law just constructed. Conversely, sorting is unaffected by the interchange, so \(H^{\rm sym}=H_s\) implies \(\mathcal T(H)=K\). An exchangeable law equals its symmetrization.
\end{proof}

\begin{corollary}[Symmetric statistics and exchangeability]\label{cor:identified-symmetric}
The distribution of every measurable statistic \(T\) satisfying \(T(x,y)=T(y,x)\) is identified by \(K\). If \((X,Y)\) is exchangeable, then \(H=H_s\), and the complete labeled joint law is identified.
\end{corollary}

\begin{proof}
Since \(T(X,Y)=T(W,Z)\), the law of \(T(X,Y)\) is determined by \(K\). If \((X,Y)\) is exchangeable, then \(H=H^{\rm sym}=H_s\) by Proposition~\ref{prop:exchangeable-center}.
\end{proof}

For every observed pair and every threshold \(t\),
\begin{gather}
X+Y=W+Z,\qquad
XY=WZ,\qquad
|X-Y|=Z-W,\label{eq:elementary-symmetric-identities}\\
\1_{\{X\le t\}}+\1_{\{Y\le t\}}
=
\1_{\{W\le t\}}+\1_{\{Z\le t\}}.\label{eq:threshold-count-identity}
\end{gather}
The law \(H_s\) is the bivariate exchangeable reconstruction of \citet[Theorem~1]{ArnoldMolchanovZiegel2020}. Equivalently, \(H_s\) is the second Janossy measure of \(\delta_X+\delta_Y\) under the normalized convention of \citet[Section~4.3]{LastPenrose2018}. In particular, for every \(t\in\R\),
\begin{gather}
\Pr(X\le t,Y\le t)=F_Z(t),\qquad
\Pr(X>t,Y>t)=\overline F_W(t),\label{eq:identified-joint-tails}\\
\Pr(W\le t<Z)=F_W(t)-F_Z(t).\label{eq:straddle-id}
\end{gather}

\section{COMPATIBLE LAWS UNDER ARBITRARY DEPENDENCE}\label{sec:arb}

All compatible laws have the same symmetrization \(H_s\). What remains unknown is how the observed values are assigned to the labels. We describe this assignment by an \emph{orientation rule}, a Borel function
\begin{equation}\label{eq:rho-def}
\rho:\{(w,z)\in\mathcal W:\ w<z\}\to[0,1]
\end{equation}
such that, conditional on \((W,Z)=(w,z)\) with \(w<z\), the latent pair equals \((w,z)\) with probability \(\rho(w,z)\) and \((z,w)\) with probability \(1-\rho(w,z)\). We set \(\rho(t,t)=1/2\) on ties. Rules agreeing \(K\)-almost everywhere on \(\{w<z\}\) define the same labeled law. Replacing \(\rho\) by \(1-\rho\) interchanges the labels.

\subsection{Orientation representation}\label{subsec:rn-param}

The density representation \eqref{eq:rn-fiber} below specializes the general construction of \citet[Proposition~1 and Example~7]{JuppRegoliAzzalini2016} to the interchange of two coordinates. Indeed, \(H+H^\top=2H_s\) implies \(H\le 2H_s\). Thus \(H_s\) itself serves as the invariant reference measure, even for discrete or singular laws.

\begin{theorem}[Orientation parametrization of the identified set]\label{thm:rn-fiber}
Let \(H_s\) be the exchangeable representative determined by \(K\). For a law \(H\) on \(\R^2\) the following three statements are equivalent.
\begin{enumerate}[(i)]
\item\label{it:arb-fiber}
\(H\in\mathcal T^{-1}(K)\).

\item\label{it:arb-rho}
Draw \((W,Z)\sim K\). For some orientation rule \(\rho\), the law \(H\) is obtained by assigning \((W,Z)\) to \((X,Y)\) with conditional probability \(\rho(W,Z)\), and \((Z,W)\) otherwise. At a tie both assignments give \((W,W)\).

\item\label{it:arb-delta}
There exists a measurable function \(\delta:\R^2\to[-1,1]\) such that
\begin{equation}\label{eq:rn-fiber}
dH=(1+\delta)\,dH_s,
\qquad
\delta(y,x)=-\delta(x,y)
\quad\text{for }H_s\text{-almost every }(x,y).
\end{equation}
\end{enumerate}

Moreover, \(\rho\) is unique \(K\)-a.e.\ on \(\{w<z\}\), and \(\delta\) is unique \(H_s\)-a.e. One may choose
\begin{equation}\label{eq:delta-rho-link}
\delta(w,z)=2\rho(w,z)-1\quad (w<z),\qquad
\delta(z,w)=1-2\rho(w,z),\qquad
\delta(t,t)=0.
\end{equation}
If \(H\) and \(H_s\) admit densities \(h\) and \(h_s\) with respect to a common dominating measure, then
\begin{equation}\label{eq:delta-density-general}
\delta(x,y)=\frac{h(x,y)}{h_s(x,y)}-1
\qquad H_s\text{-a.e. on }\{h_s>0\},
\end{equation}
with the convention \(\delta=0\) on \(\{h_s=0\}\).
\end{theorem}

\begin{proof}
\textup{(\ref{it:arb-fiber})}\(\Rightarrow\)\textup{(\ref{it:arb-rho})}.
Since the spaces are standard Borel, a regular conditional law \(\kappa_{w,z}\) of \((X,Y)\) given \((W,Z)=(w,z)\) exists. For \(K\)-almost every \((w,z)\) it is supported on \(\{(w,z),(z,w)\}\). For \(w<z\) the function \(\rho(w,z)=\kappa_{w,z}(\{(x,y):x<y\})\) gives the mass of the first ordering. It is Borel because the set is fixed.

\textup{(\ref{it:arb-rho})}\(\Rightarrow\)\textup{(\ref{it:arb-delta})}.
Define \(\delta\) by \eqref{eq:delta-rho-link}. It is measurable, antisymmetric and bounded by one. For every Borel \(B\), the orientation representation and \eqref{eq:sym-measure} give
\[
H(B)=\int_{\mathcal W}
\left[\rho(w,z)\1_B(w,z)+(1-\rho(w,z))\1_B(z,w)\right]K(dw,dz)
=\int_B(1+\delta)\,dH_s.
\]
On the diagonal this holds because \(\delta(t,t)=0\) and the two assignments coincide.

\textup{(\ref{it:arb-delta})}\(\Rightarrow\)\textup{(\ref{it:arb-fiber})}.
Since \(H_s\) is exchangeable and \(\delta(y,x)=-\delta(x,y)\),
\(dH^\top=(1-\delta)\,dH_s.\)
Consequently,
\(dH+dH^\top=2\,dH_s,\)
so \(H^{\rm sym}=H_s\). Proposition~\ref{prop:exchangeable-center} gives \(H\in\mathcal T^{-1}(K)\).

The two uniqueness assertions follow from uniqueness of conditional laws and of the Radon--Nikodym derivative, respectively. For densities, \eqref{eq:rn-fiber} gives \(h=(1+\delta)h_s\) almost everywhere, which proves \eqref{eq:delta-density-general}.
\end{proof}

\begin{remark}[The identified center and the hidden orientation]\label{rem:orientation}
The observed law determines \(H_s\) without any assumption of exchangeability. On \(\{w<z\}\) the rules \(\rho\equiv\tfrac12\), \(\rho\equiv1\), and \(\rho\equiv0\) correspond, respectively, to fair labeling, assigning the smaller value to \(X\), and assigning it to \(Y\).
\end{remark}

\subsection{Marginals and sharp bounds}\label{subsec:arb-marginals}
\begin{theorem}[Marginals of compatible laws]\label{thm:rn-marginals}
Let $H\in\mathcal T^{-1}(K)$ with orientation rule $\rho$ and antisymmetric perturbation $\delta$ as in
Theorem~\ref{thm:rn-fiber}. For every \(t\in\R\),
\begin{gather}
F_X(t)=M(t)+\mathcal E_\rho(t),\qquad
F_Y(t)=M(t)-\mathcal E_\rho(t),\label{eq:general-marginals}\\
\mathcal E_\rho(t)
:=\frac12\,\mathbb E\!\big[(2\rho(W,Z)-1)\,\1_{\{W\le t<Z\}}\big],
\qquad (W,Z)\sim K,\label{eq:Ed-conditional}\\
\mathcal E_\rho(t)
=\iint_{\{x\le t<y\}} \delta(x,y)\,dH_s(x,y).\label{eq:deviation-integral}
\end{gather}
\end{theorem}

\begin{proof}
The event \(\{X\le t\}\) is the disjoint union of \(\{Z\le t\}\) and the straddling event with the smaller value assigned to \(X\). Thus
\(F_X(t)=F_Z(t)+\mathbb E[\rho(W,Z)\1_{\{W\le t<Z\}}]\).
Using \eqref{eq:straddle-id} gives \eqref{eq:general-marginals}--\eqref{eq:Ed-conditional}. Replacing \(\rho\) by \(1-\rho\) gives \(F_Y\). Under \(H_s\), the two strict orientations have equal conditional probability, so \eqref{eq:delta-rho-link} gives
\[
\mathbb E_{H_s}[\delta(X,Y)\1_{\{X\le t<Y\}}\mid W,Z]
=\tfrac12(2\rho(W,Z)-1)\1_{\{W\le t<Z\}}.
\]
Taking expectations proves \eqref{eq:deviation-integral}.
\end{proof}

Since \(|2\rho-1|\le1\), we obtain the equivalent bounds
\begin{gather}
F_Z(t)\le F_X(t),F_Y(t)\le F_W(t),\qquad t\in\R,\label{eq:obvious-bounds}\\
\bigl|F_X(t)-M(t)\bigr|
=
\bigl|F_Y(t)-M(t)\bigr|
\le \frac{F_W(t)-F_Z(t)}{2}.\label{eq:centered-bounds}
\end{gather}
Both bounds are sharp. Taking \((X,Y)=(W,Z)\) gives \((F_X,F_Y)=(F_W,F_Z)\) at all thresholds. Interchanging the labels gives the opposite endpoints.

These pointwise bounds do not characterize the possible marginals. One orientation rule must work at all thresholds. For example, let \(K\) give probability \(1/2\) to each of \((0,3)\) and \((1,2)\). The uniform laws on \(\{0,3\}\) and \(\{1,2\}\) satisfy \eqref{eq:sum-invariant} and \eqref{eq:obvious-bounds} as proposed marginals. Yet the first proposed law requires \(\Pr\{X\in\{0,3\}\}=1\). This event is possible only for the first observed pair, which has probability \(1/2\).

\begin{corollary}[Exact conditional-exceedance set]\label{cor:cond-tail-bounds}
Fix \(t\in\R\). Among compatible laws for which \(\Pr(Y>t)>0\), the identified set of \(\Pr(X>t\mid Y>t)\) is
\[
\begin{cases}
[\overline F_W(t)/\overline F_Z(t),1],&\overline F_W(t)>0,\\[1mm]
\{0\},&\overline F_W(t)=0<\overline F_Z(t).
\end{cases}
\]
If \(\overline F_Z(t)=0\), then \(\Pr(Y>t)=0\) for every compatible law and the conditional probability is undefined throughout the identified set.
\end{corollary}

\begin{proof}
For a positive denominator, \eqref{eq:identified-joint-tails} gives \(\Pr(X>t\mid Y>t)=\overline F_W(t)/\overline F_Y(t)\), where \(\overline F_W(t)\le\overline F_Y(t)\le\overline F_Z(t)\). Taking \(\rho(w,z)=r\) for \(w<z\), \(0\le r\le1\), makes \(\overline F_Y(t)=\overline F_W(t)+r(F_W(t)-F_Z(t))\) range over this interval. This proves attainment when the numerator is positive. A zero numerator gives zero whenever the denominator is positive. If \(\overline F_Z(t)=0\), no positive denominator exists.
\end{proof}

\section{RECOVERY UNDER INDEPENDENCE}\label{sec:indep}

Under \(X\perp Y\), \(F_Z=F_XF_Y\) and \(\overline F_W=\overline F_X\,\overline F_Y\), equivalently,
\begin{equation}\label{eq:indep-WZ-add}
F_W(t)=F_X(t)+F_Y(t)-F_X(t)F_Y(t),\qquad
F_Z(t)=F_X(t)F_Y(t).
\end{equation}
We first assume that \(K\) is known, and then that only \(F_W,F_Z\) are known.

\subsection{The independent representative for a fixed observed law}\label{subsec:indep-fixedK}

Let
\(R(x,y):=M(x)M(y)-H_s(x,y)\) for \(x,y\in\R\).
Since both marginals of \(H_s\) equal \(M\),
\[
R(x,y)=-\operatorname{Cov}_{H_s}
\bigl(\1_{\{X\le x\}},\1_{\{Y\le y\}}\bigr),
\qquad |R(x,y)|\le1/4.
\]
The bound follows from Cauchy--Schwarz, since each indicator has variance at most \(1/4\). No independence is assumed here.

\citet{BromekKowalczyk1986} discuss independence for unordered pairs. Symmetrizing a product gives an equal mixture of two products with interchanged marginals. \citet[Section~4.1]{HallZhou2003} obtain a related factorization for mixtures of two product densities.

\begin{theorem}[Independent representative]\label{thm:indep-fixedK}
Let \(K\) be a probability law supported on \(\mathcal W\), and let \(H_s\)
be its exchangeable representative. Then the following two conditions are equivalent.
\begin{enumerate}[(i)]
\item\label{it:fixedK-indep-exists}
The identified set \(\mathcal T^{-1}(K)\) contains an independent law.

\item\label{it:fixedK-rankone}
There exists a function \(A:\R\to\R\) such that
\begin{equation}\label{eq:R-rankone}
R(x,y)=A(x)A(y),\qquad x,y\in\R.
\end{equation}
\end{enumerate}

In this case the marginal cdfs and the joint cdf of an independent representative are
\begin{gather}
F_X:=M+A,\qquad
F_Y:=M-A,\label{eq:FXFY-from-A}\\
H_A(x,y)=\bigl(M(x)+A(x)\bigr)\bigl(M(y)-A(y)\bigr).\label{eq:fixedK-product-cdf}
\end{gather}
This representative is unique up to interchange. Every finite matrix \([R(t_i,t_j)]_{i,j=1}^m\) is positive semidefinite and has rank at most one. The independent representative has equal marginals if and only if \(R\equiv0\).
\end{theorem}

\begin{proof}
For an independent representative put \(A=(F_X-F_Y)/2\). By \eqref{eq:sum-invariant}, \(M=(F_X+F_Y)/2\). Symmetrization gives
\[
H_s(x,y)=\tfrac12\bigl(F_X(x)F_Y(y)+F_Y(x)F_X(y)\bigr),
\]
so \(M(x)M(y)-H_s(x,y)=A(x)A(y)\).

Conversely, assume \eqref{eq:R-rankone}. For \(s<t\), the probability assigned by \(H_s\) to the square \((s,t]^2\) satisfies
\[
0\le H_s((s,t]^2)
=[M(t)-M(s)]^2-[A(t)-A(s)]^2.
\]
Thus \(\lvert A(t)-A(s)\rvert\le M(t)-M(s)\). Hence \(M+A\) and \(M-A\) are nondecreasing. The same bound and right-continuity of \(M\) give right-continuity of \(M\pm A\). Moreover, \(A(t)^2=R(t,t)=M(t)^2-F_Z(t)\) tends to zero at both tails, so both functions have limits zero and one. They are therefore cdfs. Let \(H_A\) be the product law with cdf \eqref{eq:fixedK-product-cdf}. Then
\[
\frac{H_A(x,y)+H_A(y,x)}2
=M(x)M(y)-A(x)A(y)=H_s(x,y).
\]
Thus \(H_A^{\rm sym}=H_s\), and Proposition~\ref{prop:exchangeable-center} gives \(H_A\in\mathcal T^{-1}(K)\).

If \(B\) is another factor, then \(B^2=A^2\) pointwise. If \(A=0\), then \(B=0\). Otherwise fix \(t_0\) with \(A(t_0)\ne0\) and choose the sign of \(B\) so that \(B(t_0)=A(t_0)\). Now \(B(x)B(t_0)=A(x)A(t_0)\) gives \(B=A\).
\end{proof}

For the copula \(uv-\phi(u)\phi(v)\), \citet[Theorem~1]{AmblardGirard2002} use the same square increment to prove that \(\phi\) is 1-Lipschitz. In \citet[Theorem~3]{BlierWong2026}, taking complementary fair Bernoulli indicators with component cdfs \(u\pm\phi(u)\) gives this copula. Our increment argument also allows jumps of \(M\).

\begin{remark}\label{rem:diag-deltaK}
For an independent representative, \(R(t,t)=A(t)^2=M(t)^2-H_s(t,t)=M(t)^2-F_Z(t)\) for all \(t\).
Hence the marginal pair \((F_W,F_Z)\) determines
\begin{equation}\label{eq:absA-from-marginals}
|A(t)|=\sqrt{M(t)^2-F_Z(t)},
\qquad t\in\R.
\end{equation}
If \(R\not\equiv0\), then for any \(t_0\in\R\) such that \(R(t_0,t_0)>0\),
\begin{equation}\label{eq:A-from-K}
A(x)=\frac{R(x,t_0)}{\sqrt{R(t_0,t_0)}},\qquad x\in\R,
\end{equation}
or its negative. Thus \((F_W,F_Z)\) determines only \(|A|\), whereas the full law \(K\) determines \(A\) up to a global sign. Equivalently, when \(R\not\equiv0\), compatibility with independence holds precisely when some \(t_0\) satisfies \(q:=R(t_0,t_0)>0\) and
\(qR(x,y)=R(x,t_0)R(y,t_0)\) for all \(x,y\).
The case \(R\equiv0\) yields the single independent representative with both marginals \(M\).
\end{remark}

\subsection{Feasibility and admissibility of the extrema marginals}\label{subsec:indep-char}

Suppose now that only \((F_W,F_Z)\) is known. Since \(W\le Z\) a.s.,
\begin{equation}\label{eq:WZ-marginal-constraint}
0\le F_Z(t)\le F_W(t)\le 1,\qquad t\in\R.
\end{equation}
Write \(|A|=\sqrt{M^2-F_Z}\) wherever the root is real and put \(u_\pm=M\pm|A|\). By \eqref{eq:indep-WZ-add} these are precisely the two values of the marginal cdfs under independence. \citet{Lamy2012} illustrates the ambiguity at a crossing. For the quadratic inversion see \citet{DumitrescuHarcourt2022}. We need to check both that the roots are real at each threshold and that they are nondecreasing across thresholds.

\begin{definition}[Feasibility]\label{def:feas}
The pair \((F_W,F_Z)\) is \emph{feasible} if
\begin{equation}\label{eq:feasibility}
M(t)^2\ge F_Z(t),\qquad t\in\R.
\end{equation}
Equivalently, both roots are real at every threshold. The inequality in \eqref{eq:feasibility} also appears in \citet[eq.~(1)]{DumitrescuKhmaladze2019}.
\end{definition}

\begin{lemma}[Feasibility criterion]\label{lem:feas}
Assume \eqref{eq:WZ-marginal-constraint}. Then each of the following conditions is equivalent to \eqref{eq:feasibility}.
\begin{gather}
\sqrt{F_Z(t)}+\sqrt{1-F_W(t)}\le1,\qquad t\in\R,\label{eq:feasibility-cs}\\
F_W(t)\ge 2\sqrt{F_Z(t)}-F_Z(t),\qquad t\in\R.\label{eq:feasibility-F}
\end{gather}
If \eqref{eq:feasibility} holds, then \(u_\pm(t)\in[0,1]\) for all \(t\).
\end{lemma}

\begin{proof}
Fix \(t\). Since \(M(t)\ge0\), feasibility is equivalent to \(F_W(t)+F_Z(t)\ge2\sqrt{F_Z(t)}\), which gives \eqref{eq:feasibility-F}. Rearranging yields \(1-F_W(t)\le(1-\sqrt{F_Z(t)})^2\). Both sides are nonnegative, so taking square roots gives \eqref{eq:feasibility-cs}, reversibly. Finally, \(|A|\le M\) and \((1-M)^2-|A|^2=1-F_W\ge0\) give \(0\le u_-\le u_+\le1\).
\end{proof}

\begin{definition}[Admissibility]\label{def:adm}
A feasible pair \((F_W,F_Z)\) is \emph{admissible} if both roots \(u_+\) and \(u_-\) are nondecreasing.
\end{definition}

\begin{lemma}[Admissibility criterion]\label{lem:adm-criterion}
Assume \((F_W,F_Z)\) is feasible. The following two conditions are equivalent.
\begin{enumerate}[(i)]
\item\label{it:adm-branches}
\((F_W,F_Z)\) is admissible.

\item\label{it:adm-ineq}
For all \(t_1<t_2\),
\begin{equation}\label{eq:adm-increments}
\bigl||A(t_2)|-|A(t_1)|\bigr|
\le
M(t_2)-M(t_1).
\end{equation}
\end{enumerate}
\end{lemma}

\begin{proof}
Both increments of \(M\pm|A|\) are nonnegative exactly when \(M(t_2)-M(t_1)\) is at least the absolute change in \(|A|\), as in \eqref{eq:adm-increments}.
\end{proof}

\subsection{Existence and the stochastically ordered solution}\label{subsec:indep-adm}

\begin{theorem}[Existence of independent components]\label{thm:indep-char}
Let \(F_W,F_Z\) be cdfs satisfying \eqref{eq:WZ-marginal-constraint}. Then the following two conditions are equivalent.
\begin{enumerate}[(i)]
\item\label{it:exist}
There exist independent \(X,Y\) with
\(F_{X\wedge Y}=F_W\) and \(F_{X\vee Y}=F_Z\).

\item\label{it:feas-adm}
\((F_W,F_Z)\) is feasible and admissible.
\end{enumerate}

For any independent solution in \textup{(\ref{it:exist})},
\(\{F_X(t),F_Y(t)\}=\{u_+(t),u_-(t)\},\qquad t\in\R.\)
Moreover, imposing \(X\le_{\mathrm{st}}Y\), meaning \(F_X(t)\ge F_Y(t)\) for every \(t\), selects the ordered solution
\begin{equation}\label{eq:ordered-sol}
F_X=M+|A|,
\qquad
F_Y=M-|A|.
\end{equation}
\end{theorem}

\begin{proof}
If an independent solution exists, set \(A=(F_X-F_Y)/2\). Then \(M=(F_X+F_Y)/2\) and \(F_Z=M^2-A^2\), so feasibility holds and \(u_+=\max(F_X,F_Y)\), \(u_-=\min(F_X,F_Y)\). Both are nondecreasing, proving admissibility.

Conversely, feasibility puts \(u_\pm\) in \([0,1]\). They inherit right-continuity from \(F_W,F_Z\), and their limits are zero and one at the two tails. Admissibility therefore makes them cdfs. The identities \(u_++u_-=F_W+F_Z\) and \(u_+u_-=F_Z\) show that independent variables with these cdfs have the required extrema marginals. The same identities determine the unordered roots for every independent solution, and the imposed stochastic order selects \eqref{eq:ordered-sol}.
\end{proof}

\subsection{All independent marginal reconstructions}
\label{subsec:indep-inversion}

At each threshold we may assign the two roots to the labels in either order. Which assignments give two cdfs?

\begin{theorem}[Global branch characterization]
\label{thm:gen-sol-indep-switch}
Suppose \((F_W,F_Z)\) is feasible and admissible. A pair of cdfs satisfies \eqref{eq:indep-WZ-add} if and only if, for some sign function \(\sigma:\R\to\{-1,1\}\), we have
\begin{gather}
B_\sigma(t):=\sigma(t)|A(t)|,
\qquad t\in\R,\label{eq:branch-magnitude}\\
|B_\sigma(t)-B_\sigma(s)|
\le M(t)-M(s),
\qquad s<t,\label{eq:branch-increments}\\
F_X=M+B_\sigma,
\qquad
F_Y=M-B_\sigma.\label{eq:recovery-switch}
\end{gather}
No regularity assumption on \(\sigma\) is needed. The values of \(\sigma\) on \(\{|A|=0\}\) are immaterial. Replacing \(\sigma\) by \(-\sigma\) interchanges \(F_X\) and \(F_Y\).
\end{theorem}

\begin{proof}
For a solution put \(B=(F_X-F_Y)/2\). The sum and product identities give \(M=(F_X+F_Y)/2\) and \(B^2=M^2-F_Z=|A|^2\), so \(B=B_\sigma\), taking \(\sigma=B/|A|\) where \(|A|>0\) and \(\sigma=1\) elsewhere. Monotonicity of \(M\pm B\) is exactly \eqref{eq:branch-increments}.

Conversely, that condition makes \(M\pm B_\sigma\) nondecreasing and forces right-continuity of \(B_\sigma\), since \(M(t)-M(s)\to0\) as \(t\downarrow s\). Also \(|B_\sigma|=|A|\to0\) at both tails, so \(M\pm B_\sigma\) are cdfs. Their sum is \(2M=F_W+F_Z\) and their product is \(M^2-B_\sigma^2=F_Z\), proving \eqref{eq:indep-WZ-add}.
\end{proof}

\begin{remark}[Effective branch switches]
\label{rem:branch-switch-location}
Let \(G:=\{t\in\R:|A(t)|>0\}\). The increment condition makes \(B_\sigma\) c\`adl\`ag and of bounded variation on compact intervals. For a direct switch at \(t\), meaning \(B_\sigma(t-)B_\sigma(t)<0\), letting \(s\uparrow t\) in \eqref{eq:branch-increments} gives
\(|A(t)|+|A(t-)|=|B_\sigma(t)-B_\sigma(t-)|\le M(t)-M(t-),\)
or \(u_-(t)\ge u_+(t-)\). This is a necessary local condition at a jump. The global increment condition must still hold.

Assume that \((F_W,F_Z)\) is feasible and admissible. For \(t\in G\),
let \(I_t=(u_-(t),u_+(t))\) and put
\(U=\bigcup_{t\in G}I_t\). Choose one sign for each connected component
of \(U\), and give \(t\) the sign of the component containing \(I_t\).
The intervals \(I_t\) lie on the probability scale. This rule gives all valid reconstructions, including those with atoms.

Indeed, for \(s<t\) in \(G\), opposite assignments preserve monotonicity
of both cdfs exactly when \(u_+(s)\le u_-(t)\), equivalently when
\(I_s\cap I_t=\varnothing\). Equal assignments always preserve
monotonicity. Thus signs agree along each chain of overlapping intervals.
The unions of the chain classes are disjoint open intervals and are
therefore the connected components of \(U\). Conversely, any choice of
signs on these components preserves monotonicity across all thresholds.
At a double root both cdfs take the common value.
Theorem~\ref{thm:gen-sol-indep-switch} then gives the claimed reconstructions.

If \(U\) is empty both marginals equal \(M\). For \(m\) components, \(1\le m<\infty\), we obtain \(2^m\) labeled pairs and \(2^{m-1}\) up to interchange. If there are infinitely many components, they are countable since each contains a rational number. This gives \(2^{\aleph_0}\) pairs even up to interchange. For continuous extrema cdfs one can instead use the components of \(G\). Nearby thresholds in \(G\) have overlapping intervals and each intervening double root separates the intervals on its two sides.

At a jump the intervals can touch without overlapping. Suppose \((F_W,F_Z)\) equals \((1/2,0)\) on \([0,1)\) and \((1,1/2)\) on \([1,2)\), with both cdfs zero before 0 and one from 2 onwards. Although \(G=[0,2)\), the intervals \((0,1/2)\) and \((1/2,1)\) give four labelings. Keeping or reversing the sign at 1 gives \(K(0,1)=1/4\) and \(1/2\), respectively, so the joint observation distinguishes them.
\end{remark}

For every sign function \(\sigma\) satisfying Theorem~\ref{thm:gen-sol-indep-switch}, the corresponding labeled independent product cdf is
\begin{equation}\label{eq:Hsigma-product}
H_\sigma(x,y)
=
\bigl(M(x)+B_\sigma(x)\bigr)
\bigl(M(y)-B_\sigma(y)\bigr),
\qquad (x,y)\in\R^2,
\end{equation}
and \(H_{-\sigma}(x,y)=H_\sigma(y,x)\).

\begin{example}[Log-logistic rigidity]\label{ex:log-logistic}
Suppose \(X\) and \(Y\) are independent with log-logistic cdfs
\[
F_i(t)=\frac{1}{1+(\alpha_i/t)^{\beta_i}},
\qquad t>0,\quad \alpha_i,\beta_i>0,\quad i=1,2.
\]
The extrema marginals give the unordered pair \(\{F_1(t),F_2(t)\}\) at every \(t\). On putting \(x=\log t\), the two logits become straight lines,
\[
\ell_i(x)=\log\!\left(\frac{F_i(e^x)}{1-F_i(e^x)}\right)
=\beta_i x-\beta_i\log\alpha_i.
\]
If the lines coincide, the cdfs are equal. Otherwise any line distinct from both meets their union in at most two points. Thus each log-logistic reconstruction must follow the same line throughout. Its slope and intercept give \(\beta_i\) and \(\alpha_i\), so both parameter pairs are identified up to interchange.
\end{example}

\begin{remark}[Local regularity and ill-conditioning]
\label{rem:indep-regularity}
By Theorem~\ref{thm:gen-sol-indep-switch}, \(M+B_\sigma\) and \(M-B_\sigma\) are cdfs. Thus \(B_\sigma\) has bounded variation, and both measures \(dM\pm dB_\sigma\) are nonnegative. It follows that \(|dB_\sigma|\le dM\), so \(dB_\sigma\ll dM\). In particular, \(B_\sigma\), \(F_X\), and \(F_Y\) are continuous wherever \(M\) is continuous and are locally absolutely continuous wherever \(M\) is locally absolutely continuous.

If \(F_W,F_Z\) are locally absolutely continuous on an open interval \(J\subset G\), continuity and \(|A|>0\) force \(\sigma\) to have a constant value \(\sigma_J\) there. Differentiating gives \(f_X=m+\sigma_J |A|'\) and \(f_Y=m-\sigma_J |A|'\) almost everywhere on \(J\), where
\[
m(t):=(f_W(t)+f_Z(t))/2,
\qquad
|A|'(t)=\frac{2M(t)m(t)-f_Z(t)}{2|A(t)|}.
\]
Near a double root, small errors in the observed probabilities can cause much larger errors in the roots. For instance, at a fixed threshold with \(M=1/2\), lowering \(F_Z\) from \(1/4\) to \(1/4-h^2\) while keeping \(M\) fixed moves each root by \(h\), for \(0<h<1/2\).
\end{remark}

\section{STATISTICAL INFERENCE}\label{sec:stat}

Let \((W_i,Z_i)_{i=1}^n\) be i.i.d.\ with law \(K\), where in this section \(n\) denotes the sample size, and define
\[
\widehat K_n(w,z)=\frac1n\sum_{i=1}^n\1_{\{W_i\le w,\,Z_i\le z\}},\quad
\widehat F_W(t)=\frac1n\sum_{i=1}^n\1_{\{W_i\le t\}},\quad
\widehat F_Z(t)=\frac1n\sum_{i=1}^n\1_{\{Z_i\le t\}}.
\]
Put \(\widehat M=(\widehat F_W+\widehat F_Z)/2\). For \(w\le z\) put \(\widehat H_s(w,z)=(\widehat K_n(w,z)+\widehat F_Z(w))/2\). Extend \(\widehat H_s\) by symmetry and set
\(\widehat R_n(x,y)=\widehat M(x)\widehat M(y)-\widehat H_s(x,y).\)

In the unit-square setting of \citet[Definition~3.1]{DumitrescuKhmaladze2019}, their colour-blind process on \(\{W\le v,Z\le u\}\), \(v\le u\), equals \(\sqrt n\,\{\widehat R_n(v,v)-2\widehat R_n(v,u)\}\) by inclusion--exclusion. Our null allows unequal marginals, so \(R\) need not vanish.

We use separate bounds for the marginal and joint empirical cdfs. For \(\alpha\in(0,1)\), define
\begin{align}
\varepsilon_{\rm marg}(n,\alpha)&=\sqrt{\frac{\log(4/\alpha)}{2n}},\label{eq:eps-marg}\\
\varepsilon_K(n,\alpha)&=
\min\left\{1,
\sqrt{\frac{\max\{8,\log(8e^2n^2/\alpha)\}}{2n}}
\right\}.\label{eq:eps-K}
\end{align}
We suppress the arguments \(n,\alpha\) below when no ambiguity can arise.

\subsection{Uniform control and identified-set bands}
\begin{proposition}[Uniform empirical control]\label{prop:stat-control}
Each of the next two bounds holds with probability at least \(1-\alpha\).
\begin{gather}
\|\widehat F_W-F_W\|_\infty\vee
\|\widehat F_Z-F_Z\|_\infty
\le\varepsilon_{\rm marg}(n,\alpha).\label{eq:marg-event}\\
\|\widehat K_n-K\|_\infty\le\varepsilon_K(n,\alpha).\label{eq:K-event}
\end{gather}
On the event \eqref{eq:K-event} we also have
\begin{equation}\label{eq:derived-K-bounds}
\|\widehat M-M\|_\infty\le\varepsilon_K,
\quad
\|\widehat H_s-H_s\|_\infty\le\varepsilon_K,
\quad
\|\widehat R_n-R\|_\infty\le3\varepsilon_K.
\end{equation}
All these estimators converge uniformly almost surely to their population counterparts.
\end{proposition}

\begin{proof}
Apply the Dvoretzky--Kiefer--Wolfowitz inequality \citep{Massart1990} to both margins and take a union bound for \eqref{eq:marg-event}. To prove \eqref{eq:K-event} directly (compare \citealp[inequality~(1.6)]{Devroye1977}), generate each pair using an independent uniform \(U\) on \((0,1)\), the quantile \(W=F_W^{-1}(U)\) and the conditional law of \(Z\) given \(W\). Since \(W\le w\) exactly when \(U\le F_W(w)\), even at atoms, it suffices to control the empirical cdf of \((U,Z)\).

At each \(u_j=j/(2n)\), \(j=1,\ldots,2n\), set \(T_j=\arctan Z\) if \(U\le u_j\) and \(T_j=2\) otherwise. Since \(\{T_j\le\arctan z\}=\{U\le u_j,Z\le z\}\), the same univariate inequality bounds the error uniformly in \(z\) at each grid point. At zero the error vanishes. Between grid points the true cdf increases by at most \(1/(2n)\). By monotonicity the error is at most the largest grid error plus \(1/(2n)\). Thus for \(1/(2n)<\varepsilon\le1\), a union bound gives
\[
\Pr\{\|\widehat K_n-K\|_\infty>\varepsilon\}
 \le 4n\exp\{-2n(\varepsilon-1/(2n))^2\}
 \le 4ne^2\exp\{-2n\varepsilon^2\}.
\]
Since \(4ne^2\le8e^2n^2\), the choice \eqref{eq:eps-K} gives \eqref{eq:K-event} when \(\varepsilon_K<1\). For \(\varepsilon_K=1\) the bound is automatic.

On \eqref{eq:K-event}, letting either argument tend to \(+\infty\) bounds both marginal errors by \(\varepsilon_K\). Averaging and \eqref{eq:Hs-wedge} give the first two bounds in \eqref{eq:derived-K-bounds}. The last follows from
\(|\widehat M(x)\widehat M(y)-M(x)M(y)|\le2\|\widehat M-M\|_\infty\).
The probability bounds are summable in \(n\) for each fixed positive tolerance, giving uniform almost-sure convergence.
\end{proof}

For simultaneous coverage of \eqref{eq:marg-event} and \eqref{eq:K-event} with probability at least \(1-\alpha\), use \(\alpha/2\) in each bound.

\begin{corollary}[Bands for every compatible marginal]\label{cor:stat-fiber-bands}
On the event \eqref{eq:marg-event}, every latent marginal cdf \(F\) compatible with \(K\) satisfies, simultaneously for all \(t\),
\begin{gather}
(\widehat F_Z(t)-\varepsilon_{\rm marg})_+
\le F(t)\le
(\widehat F_W(t)+\varepsilon_{\rm marg})\wedge1.\label{eq:stat-fiber-bands}\\
|F(t)-\widehat M(t)|
\le\frac{\widehat F_W(t)-\widehat F_Z(t)}2+\varepsilon_{\rm marg}.\label{eq:stat-centered-bands}
\end{gather}
The bands are equivalent and hold simultaneously with probability at least \(1-\alpha\).
\end{corollary}

\begin{proof}
Apply \eqref{eq:marg-event} to \(F_Z\le F\le F_W\). Before truncation to \([0,1]\) the interval is centered at \(\widehat M\). Since \(0\le F\le1\), truncation does not affect membership.
\end{proof}

\subsection{Necessary conditions for independence and reconstruction}
Let
\[
D=(F_W+F_Z)^2-4F_Z,
\qquad
\widehat D_n=(\widehat F_W+\widehat F_Z)^2-4\widehat F_Z,
\qquad
\widehat A_n^{\rm mag}=\frac12\sqrt{(\widehat D_n)_+}.
\]

\begin{proposition}[Marginal feasibility screen and local recovery]\label{prop:stat-marginal}
Suppose the observed law has an independent representative.

\emph{Feasibility.} With probability at least \(1-\alpha\),
\begin{equation}\label{eq:feas-screen-stat}
\widehat F_W(t)+\varepsilon_{\rm marg}
\ge
2\sqrt{(\widehat F_Z(t)-\varepsilon_{\rm marg})_+}
-(\widehat F_Z(t)-\varepsilon_{\rm marg})_+
\quad\text{for all }t.
\end{equation}
Any violation rejects compatibility with independence at level \(\alpha\).

\emph{Recovery.} If \(C\subset\R\) is compact, \(\inf_C|A|\ge\eta>0\), and \(\varepsilon_{\rm marg}<\eta^2\), then, with probability at least \(1-\alpha\),
\begin{equation}\label{eq:marginal-recovery-bound}
\sup_C|\widehat A_n^{\rm mag}-|A||
\le\frac{\varepsilon_{\rm marg}}{\eta+\sqrt{\eta^2-\varepsilon_{\rm marg}}}.
\end{equation}
On \eqref{eq:marg-event}, even without separation, \(\|\widehat A_n^{\rm mag}-|A|\|_\infty\le\sqrt{\varepsilon_{\rm marg}}\). For a specified branch the raw estimates \(\widehat M\pm\sigma\widehat A_n^{\rm mag}\) have error at most \(\varepsilon_{\rm marg}\) plus the corresponding local or global bound. The extrema marginals determine \(|A|\) but need not determine the sign.

\emph{Admissibility.} On the event \eqref{eq:marg-event}, the empirical magnitude obeys the global admissibility screen
\begin{equation}\label{eq:stat-admissibility-screen}
|\widehat A_n^{\rm mag}(t)-\widehat A_n^{\rm mag}(s)|
\le\widehat M(t)-\widehat M(s)+2\sqrt{\varepsilon_{\rm marg}}+2\varepsilon_{\rm marg},\quad s<t.
\end{equation}
Thus a violation at any two thresholds also rejects the existence of an independent representation at level at most \(\alpha\).
\end{proposition}

\begin{proof}
Since \(u\mapsto2\sqrt u-u\) is nondecreasing on \([0,1]\), \eqref{eq:feasibility-F} and \eqref{eq:marg-event} give \eqref{eq:feas-screen-stat}. On the unit square the absolute partial derivatives of \((u+v)^2-4v\) sum to 4. Hence \(\|\widehat D_n-D\|_\infty\le4\varepsilon_{\rm marg}\) on \eqref{eq:marg-event}. Since \(D=4|A|^2\), the inequality \(|\sqrt{x_+}-\sqrt{y_+}|\le\sqrt{|x-y|}\) gives the global bound. On \(C\) we have \(\widehat D_n\ge4(\eta^2-\varepsilon_{\rm marg})>0\). The error in the magnitude is therefore \(|\widehat D_n-D|/[2(\sqrt{\widehat D_n}+\sqrt D)]\). Using the lower bounds for the two square roots gives \eqref{eq:marginal-recovery-bound}. Adding the midpoint error \(\|\widehat M-M\|_\infty\le\varepsilon_{\rm marg}\) gives the marginal bounds. Finally, apply \eqref{eq:adm-increments} at \(s<t\). Allowing for the errors in the magnitude and the midpoint at each of these two thresholds gives \eqref{eq:stat-admissibility-screen}.
\end{proof}

If \eqref{eq:feasibility-F} fails at any threshold, then \eqref{eq:feas-screen-stat} eventually fails there almost surely, by uniform convergence and \(\varepsilon_{\rm marg}\to0\) at fixed \(\alpha\).

\emph{When can the admissibility test reject?}
At the 5\% level, \eqref{eq:stat-admissibility-screen} alone cannot reject before \(n=13\,744\). To see why, write \(u=\widehat F_W\), \(v=\widehat F_Z\), \(m=(u+v)/2\), \(a=\widehat A_n^{\rm mag}\) and \(d=u-v\). The two estimates, with a negative discriminant replaced by zero, are \(m-a=v+g\) and \(m+a=u-g\), where \(g=d/2-a\). Since \(d^2/4-(m^2-v)=v(1-u)\ge0\), we have \(g\ge0\). Also
\[
 2a=\sqrt{\big((2m-1)^2+2d-1\big)_+}\ge (2d-1)_+,
 \qquad
 g\le\tfrac12\min(d,1-d)=\tfrac14-\tfrac12|d-1/2|.
\]
For \(s<t\), \(|a(t)-a(s)|-[m(t)-m(s)]\) is the larger of the two drops of the estimated roots. Neither drop exceeds \(\sup g\), since \(u,v\) are nondecreasing.

If \(4\nmid n\), then \(g\le1/4-1/(4n)\). Indeed, \(nd\) is an integer, so either \(|d-1/2|\ge1/(2n)\) or \(d=1/2\). In the latter case \(a=|v-1/4|\ge1/(4n)\) since \(nv\) is an integer. The allowance \(L_n=2\sqrt{\varepsilon_{\rm marg}}+2\varepsilon_{\rm marg}\) decreases with \(n\). At 5\%, \eqref{eq:eps-marg} gives \(L_{13740}>1/4>L_{13744}\) and \(L_{13743}>0.249985>1/4-1/(4\cdot13743)\). This rules out rejection through \(n=13\,743\). At \(n=13\,744\) take proportions \(1/4,1/2,1/4\) of pairs \((0,0),(0,2),(1,2)\). From threshold 0 to 1 the lower root falls from \(1/2\) to \(1/4\), so the test rejects.

\emph{Testing the joint law.}
On a fixed grid \(t_1<\cdots<t_m\) put \(B_{ij}=\widehat R_n(t_i,t_j)\) and define
\[
\Gamma_n:=\inf_{v\in[-1/2,1/2]^m}
\max_{1\le i,j\le m}|B_{ij}-v_i v_j|.
\]

\begin{corollary}[Test for positive semidefiniteness and rank at most one]\label{cor:fullK-screen}
If \(K\) has an independent representative, then
\(\Pr\{\Gamma_n>3\varepsilon_K(n,\alpha)\}\le\alpha\).
\end{corollary}

\begin{proof}
On \eqref{eq:K-event}, take \(v_i=A(t_i)\) in the infimum and use \eqref{eq:derived-K-bounds}, since \(|A|\le1/2\).
\end{proof}

Evaluating the objective at a trial vector gives only an upper bound. We can certify rejection whenever the right side below exceeds \(3\varepsilon_K\).
\[
\Gamma_n\ge\max\left\{\max_i(-B_{ii})_+,\ \max_{i,j,k}|B_{ii}B_{jk}-B_{ij}B_{ik}|\right\}.
\]
Indeed, \(vv^{\mathsf T}\) has nonnegative diagonal and all its two-by-two minors vanish. Each entry of both matrices has absolute value at most \(1/4\), by the covariance bound for \(B\). Expanding the difference of the two minors gives four entry errors, each multiplied by a number of absolute value at most \(1/4\). Taking the infimum proves the bound.

Taking \(v=0\) gives \(\Gamma_n\le1/4\). Thus this test cannot reject when \(3\varepsilon_K\ge1/4\), in particular for \(n\le1568\) at 5\%. Table~\ref{tab:calibration} gives the thresholds. Crossing a sample-size cutoff does not guarantee useful power.
\begin{table}[ht]
\centering
\begin{tabular}{rccc}
\hline
\(n\) & \(\varepsilon_K\) & \(3\varepsilon_K\) & \(2\sqrt{\varepsilon_{\rm marg}}+2\varepsilon_{\rm marg}\)\\
\hline
100     & 0.28536 & 0.85607 & 1.06551\\
1000    & 0.10220 & 0.30661 & 0.52632\\
2000    & 0.07463 & 0.22388 & 0.43006\\
10000   & 0.03570 & 0.10711 & 0.27293\\
100000  & 0.01227 & 0.03680 & 0.14619\\
\hline
\end{tabular}
\caption{Uniform radius and screen allowances at \(\alpha=0.05\).}\label{tab:calibration}
\end{table}

Fix a reference threshold (anchor) \(t_0\in\R\) and define, when \(\widehat R_n(t_0,t_0)>0\),
\[
\widehat A_{t_0}(x)=\frac{\widehat R_n(x,t_0)}{\sqrt{\widehat R_n(t_0,t_0)}},
\qquad
\widehat F_\pm=\widehat M\pm\widehat A_{t_0}.
\]

\begin{proposition}[Anchored full-law reconstruction]\label{prop:stat-anchored}
Suppose that \eqref{eq:R-rankone} holds and that the chosen threshold satisfies \(R(t_0,t_0)\ge r>0\). Let \(\varepsilon_K(n,\alpha)<r/2\).
With probability at least \(1-\alpha\), one has
\(\widehat R_n(t_0,t_0)\ge r/2\) and, after one global sign choice,
\begin{equation}\label{eq:anchor-bound}
\|\widehat A_{t_0}-A\|_\infty
\le C_r\varepsilon_K(n,\alpha),
\qquad
C_r=3\sqrt{\frac2r}+\frac{1}{(1+\sqrt2)r}.
\end{equation}
Each raw marginal then has uniform error at most \((1+C_r)\varepsilon_K\). On \eqref{eq:K-event} this holds for all such anchors simultaneously, with a possible interchange for each anchor. One may thus choose the anchor from the sample, using \(\widehat R_n(t_0,t_0)\ge r+\varepsilon_K\) as a sufficient condition. The guarantee is unconditional and need not hold given the selected anchor.
\end{proposition}

\begin{proof}
Work on \eqref{eq:K-event}, and put \(q=R(t_0,t_0)\), \(\widehat q=\widehat R_n(t_0,t_0)\), and \(\varepsilon=\varepsilon_K\). By \eqref{eq:derived-K-bounds},
\(|\widehat R_n(x,t_0)-R(x,t_0)|\le3\varepsilon.\)
Furthermore, \(R(t,t)=D(t)/4\) and \(\widehat R_n(t,t)=\widehat D_n(t)/4\). The discriminant bound from Proposition~\ref{prop:stat-marginal} gives \(|\widehat q-q|\le\varepsilon\), so \(\widehat q\ge r/2\). Choose the sign so that \(A(t_0)=\sqrt q\). Since \(R(x,t_0)=A(x)\sqrt q\) and \(|A(x)|\le1/2\),
\[
\begin{aligned}
|\widehat A_{t_0}(x)-A(x)|
&\le \frac{3\varepsilon}{\sqrt{\widehat q}}
 +|A(x)|\frac{|\widehat q-q|}{\sqrt{\widehat q}(\sqrt{\widehat q}+\sqrt q)}\\
&\le\left(3\sqrt{\frac2r}+\frac{1}{(1+\sqrt2)r}\right)\varepsilon.
\end{aligned}
\]
Adding the midpoint error gives the marginal bound. All inequalities hold simultaneously in \(t_0\), and \(|\widehat q-q|\le\varepsilon\) gives the stated sufficient condition.
\end{proof}

\emph{Obtaining cdfs from the estimates.}
Plug-in roots can decrease \citep{DumitrescuHarcourt2022}. For either ordered root \(f=\widehat M\pm\widehat A_n^{\rm mag}\) or either anchored estimate \(f=\widehat F_\pm\) when defined, take the running maximum clipped to \([0,1]\),
\[
 \widetilde f(t)=\min\{1,\max\{0,\sup_{s\le t}f(s)\}\}.
\]
The raw curves are right-continuous steps with tails zero and one. Thus \(\widetilde f\) is a cdf, and the operation preserves pointwise order. For any cdf \(F\) and \(e=\|f-F\|_\infty\), monotonicity gives \(F(t)-e\le f(t)\le\sup_{s\le t}f(s)\le F(t)+e\). Clipping keeps the error within \(e\). Hence the global bounds \(\varepsilon_{\rm marg}+\sqrt{\varepsilon_{\rm marg}}\) and \((1+C_r)\varepsilon_K\) still hold on the same events with the same labels. The local bound \eqref{eq:marginal-recovery-bound} alone is insufficient since the maximum may use earlier values outside \(C\). Correcting the two cdfs separately need not preserve their sum or reproduce the empirical extrema distributions.

\subsection{A conditional compatibility test}
\label{subsec:conditional-test}
Replace each value in a pair by the index of its bin, retaining the unordered pair of indices. The resulting table is \emph{compatible} if it can be obtained from two independent bin indices. Their distributions may differ. Number consecutive bins from left to right and assign each cutpoint to the bin on its left.

\begin{theorem}[Four consecutive bins]\label{thm:four-bins}
The law \(K\) admits an independent representative if and only if every partition of \(\R\) into at most four consecutive bins by rational cutpoints gives a compatible table. Three consecutive bins do not suffice in general.
\end{theorem}

\begin{proof}
Binning preserves independence. At the bin boundaries the matrix of \(R\) for the table equals the matrix for \(K\) at the cutpoints, since the lower rectangles describe the same events. Other thresholds on the bin indices repeat rows and columns or give zeros. By Theorem~\ref{thm:indep-fixedK} the table is compatible exactly when the cutpoint matrix has the form \(vv^{\mathsf T}\).

Suppose all these tables are compatible. Then \(R(t,t)\ge0\) for rational \(t\). If all these entries vanish, using two cuts gives \(R(x,y)=0\) on \(\mathbb Q^2\). Otherwise fix a rational \(t_0\) with \(q=R(t_0,t_0)>0\). The distinct cuts among \(x,y,t_0\) give \(qR(x,y)=R(x,t_0)R(y,t_0)\) for all rational \(x,y\). Letting rational arguments decrease to real arguments extends either identity by right-continuity. Now apply Remark~\ref{rem:diag-deltaK}.

For sharpness, sort a pair on \(\{1,2,3,4\}\) whose exchangeable table of cell probabilities is \(P\) below. Its margins are uniform, and summing lower rectangles gives
\[
 P=\frac1{64}\begin{pmatrix}3&4&6&3\\4&4&2&6\\6&2&4&4\\3&6&4&3\end{pmatrix},
 \qquad [R(i,j)]_{i,j=1}^3=\frac1{64}\begin{pmatrix}1&1&-1\\1&1&1\\-1&1&1\end{pmatrix}.
\]
Every restriction to at most two cuts factors, even if some cuts give the same split. The full matrix cannot factor since the product of its three upper off-diagonal entries is negative, whereas for \(vv^{\mathsf T}\) it equals \((v_1v_2v_3)^2\).
\end{proof}

\citet{Haber1982} studies independence in intraclass tables. \citet{ChenLiQinYu2021} consider parametric homogeneity tests. We test compatibility with independence allowing unequal margins and ties.

Use at most four Borel bins, fixed or chosen measurably from the pooled multiset of all \(2n\) values without their pair associations. Discard empty bins. If only one remains, do not reject. Otherwise let \(c_j\) be the number of pooled values in bin \(j\), \(1\le j\le m\). For a subset \(B\) of indices, \(s_B=\sum_{j\in B}c_j\) counts values in these bins and \(z_B\) counts pairs with both values there. Using only the pooled values, choose one set from each complementary pair of nonempty proper subsets. Write \(\mathcal B\) for this family and \(J=|\mathcal B|=2^{m-1}-1\).

If \(B\) contains \(k\) latent \(X\)-values, it contains \(s_B-k\) latent \(Y\)-values. For each integer \(\max(0,s_B-n)\le k\le\min(n,s_B)\), let \(H_{B,k}\) have the hypergeometric law for \(s_B-k\) draws from \(n\) items with \(k\) successes. Retain the counts that pass both tail tests,
\[
I_B=\left\{k:\Pr(H_{B,k}\le z_B)>\frac{\alpha}{2J},\quad
                  \Pr(H_{B,k}\ge z_B)>\frac{\alpha}{2J}\right\}.
\]
Both tails include the observed count. A single allocation must pass for every tested set.

\begin{proposition}[Conditional compatibility test]
\label{prop:conditional-compatibility}
Let \(0<\alpha<1\). Write \(r_j\) for a proposed count of latent \(X\)-values in bin \(j\). Reject if no integer vector \(r\) satisfies
\[
0\le r_j\le c_j,\qquad \sum_{j=1}^m r_j=n,\qquad
\sum_{j\in B}r_j\in I_B\quad(B\in\mathcal B).
\]
If \(K\) admits an independent representative, rejection has probability at most \(\alpha\). For that product law, the bound holds conditionally on the unpaired latent \(X\)- and \(Y\)-samples.
\end{proposition}

\begin{proof}
Under the product law, condition on the two unpaired multisets. This fixes the bins and tested subsets. Since the samples are independent and each is exchangeable, a uniform random permutation of the indices gives their conditional matching, even with ties. Let \(r_j\) be the true counts of \(X\)-values and \(r_B=\sum_{j\in B}r_j\). The \(s_B-r_B\) values of \(Y\) in \(B\) are matched to a uniform subset of the \(X\)-sample, so \(z_B\) has law \(H_{B,r_B}\). For either tail the probability of a \(p\)-value at most \(\alpha/(2J)\) is at most \(\alpha/(2J)\). Indeed, the corresponding rejection region is the largest tail of probability at most this bound, possibly empty. By a union bound over the \(2J\) tails the true vector remains feasible with conditional probability at least \(1-\alpha\). Averaging proves the claim since rejection depends only on the observed pairs.
\end{proof}

For a given partition the rule requires only integer enumeration and hypergeometric tails. For example, take four pairs \((0,0)\) and four pairs \((1,1)\), with separate bins for 0 and 1. For the first bin only \(k=4\) gives a positive upper tail, equal to \(1/\binom{8}{4}=1/70<0.05/2\). The conditional test rejects at 5\%, whereas Corollary~\ref{cor:fullK-screen} cannot reject for \(n=8\). This example gives no general comparison of power.

\begin{theorem}[Consistency of the conditional test]\label{thm:matching-consistency}
For any fixed partition into at most four bins whose population table is incompatible, the test of Proposition~\ref{prop:conditional-compatibility} eventually rejects almost surely at any fixed level \(0<\alpha<1\).

Enumerate all partitions with at most three rational cutpoints. At sample size \(n\), test partitions \(j=1,\ldots,n\) at levels \(\alpha 2^{-j}\) and reject if any test rejects. This test has level at most \(\alpha\) for each \(n\) and eventually rejects almost surely whenever \(K\) has no independent representative.
\end{theorem}

\begin{proof}
On nonrejection take a feasible allocation and set \(p=r/n\), \(q=(c-r)/n\), restoring zeros for empty bins. If only one bin is occupied, concentrate both vectors there. Write \(p_B=\sum_{j\in B}p_j\) and similarly for \(q_B\). For each tested \(B\), \(H_{B,r_B}\) has mean \(np_Bq_B\) and variance at most \(n/4\), since draws without replacement have success indicators with nonpositive pairwise covariances. Both tails exceed \(\alpha/(2J)\). Applying Chebyshev's inequality to the tail away from the mean gives
\[
 |z_B/n-p_Bq_B|\le\sqrt{J/(2\alpha n)}.
\]
The discrepancy is unchanged by complementation since \(z_{B^c}=n-s_B+z_B\) and \(p_B+q_B=s_B/n\). It vanishes for the empty and full sets. Thus all discrepancies tend to zero along any sequence of nonrejections, since \(J\le7\).

If nonrejection recurs infinitely often, take a subsequence along which both vectors converge. By the strong law, for every \(B\) the population probability of both indices lying in \(B\) equals the product of the two limiting probabilities. Singletons give the diagonal cells. For \(i\ne j\), subtracting both diagonal cells from the probability for \(\{i,j\}\) gives the unordered cell \(\{i,j\}\). Thus the limiting vectors generate the entire table, a contradiction.

The union bound gives size at most \(\sum_{j\ge1}\alpha 2^{-j}=\alpha\). By Theorem~\ref{thm:four-bins}, any incompatible law has an incompatible table at a fixed index \(j\). Its test is included for all \(n\ge j\) at a fixed positive level, so the first assertion applies.
\end{proof}

\section{IDENTIFICATION FROM UNLABELED OBSERVATIONS}\label{sec:finite-labels}

Let \(X=(X_1,\ldots,X_n)\) have law \(P\) on \(E^n\), with \(E=\R^k\), \(k\ge1\). Here \(n\ge2\) counts whole vectors. We observe them without labels, retaining multiplicities. Let \(s_n:E^n\to E^n_\uparrow\) sort them in lexicographic order, keeping each vector intact. The order is Borel, so the sorted space and sorting map are Borel.

Write \(\pi x=(x_{\pi^{-1}(1)},\ldots,x_{\pi^{-1}(n)})\) for \(\pi\in\mathfrak S_n\). For sorted \(y\), the possible labelings form the orbit \(\mathcal O_y=\{\pi y:\pi\in\mathfrak S_n\}=s_n^{-1}(\{y\})\). The permutations fixing \(y\) form its stabilizer \(G_y\). Put \(\mathcal T_n(P)=P\circ s_n^{-1}=Q\) and \(\mathcal T_n^{-1}(Q)=\{P'\in\mathcal P(E^n):\mathcal T_n(P')=Q\}\). Since an invariant Borel set contains \(x\) exactly when it contains \(s_n(x)\), the invariant events generate precisely \(\sigma(s_n)\). The next representation specializes \citet[Proposition~1 and Example~7]{JuppRegoliAzzalini2016} to permutations.

\begin{proposition}[Conditional relabeling representation]
\label{prop:finite-fiber}
A probability law \(P'\) belongs to \(\mathcal T_n^{-1}(Q)\) if and only if there is a probability kernel \(y\mapsto\kappa_y\) from \(E^n_\uparrow\) to \(E^n\) such that
\begin{equation}\label{eq:finite-orbit-kernel}
\kappa_y(\mathcal O_y)=1
\quad Q\text{-a.e.},
\qquad
P'(B)=\int_{E^n_\uparrow}\kappa_y(B)\,Q(dy)
\end{equation}
for every Borel \(B\subset E^n\). For fixed \(P'\), the kernel is unique \(Q\)-almost everywhere and is a regular conditional law of the labeled vector given its sorted value.
\end{proposition}

\begin{proof}
By the support condition, \eqref{eq:finite-orbit-kernel} gives \(P'(B\cap s_n^{-1}(C))=\int_C\kappa_y(B)\,Q(dy)\) for Borel \(B,C\). Taking \(B=E^n\) gives the sorted law \(Q\), and the identity shows that \(\kappa_y\) is the required conditional law. Conversely, if the sorted law is \(Q\), a regular conditional law given \(s_n(X)=y\) exists under \(P'\) and is unique \(Q\)-almost everywhere since the spaces are standard Borel. Its sorted law is \(\delta_y\) for \(Q\)-almost every \(y\), giving the support condition. Integration gives \eqref{eq:finite-orbit-kernel}.
\end{proof}

\begin{corollary}[Permutation lifts and stabilizers]
\label{cor:finite-permutation-lifts}
For \(Q\)-almost every \(y\), the kernel in Proposition~\ref{prop:finite-fiber} has the canonical permutation lift
\begin{equation}\label{eq:finite-permutation-lift}
\alpha_y(\pi)
:=\frac{\kappa_y(\{\pi y\})}{|G_y|},
\qquad
\kappa_y
=\sum_{\pi\in\mathfrak S_n}\alpha_y(\pi)\,\delta_{\pi y}.
\end{equation}
Thus we may draw \(Y\sim Q\), choose \(\pi\) with probabilities \(\alpha_Y\), and return \(\pi Y\). A different conditional distribution of permutations gives the same kernel exactly when it gives each left coset \(\pi G_y\) mass \(\kappa_y(\{\pi y\})\).
\end{corollary}

\begin{proof}
The numerator is measurable by integration over the Borel graph of \(y\mapsto\pi y\), and the denominator counts finitely many measurable equalities. Exactly the \(|G_y|\) permutations in \(\pi G_y\) give \(\pi y\). Splitting its mass equally among them proves \eqref{eq:finite-permutation-lift} and explains the freedom at ties.
\end{proof}

\begin{corollary}[Unique exchangeable representative]\label{cor:finite-sym}
Let \(U_y\) be the uniform law on \(\mathcal O_y\), equivalently \((n!)^{-1}\sum_{\pi\in\mathfrak S_n}\delta_{\pi y}\). Define
\begin{equation}\label{eq:finite-exchangeable-center}
P_Q^{\rm ex}(B):=\int U_y(B)\,Q(dy).
\end{equation}
This is the symmetrization of every member of \(\mathcal T_n^{-1}(Q)\) and its unique exchangeable member. The distribution of every measurable permutation-invariant statistic is identified.
\end{corollary}

\begin{proof}
A uniform permutation sends any labeling to \(U_y\), since each arrangement occurs \(|G_y|\) times. Averaging over \(Q\) gives \eqref{eq:finite-exchangeable-center}. Exchangeable laws are unchanged by this averaging, and every invariant statistic satisfies \(f(X)=f(s_n(X))\).
\end{proof}

For \(n=2\), \(k=1\) and \(y=(w,z)\) with \(w<z\), we recover \(\alpha_y(e)=\rho(w,z)\) and \(\alpha_y((12))=1-\rho(w,z)\). At a tie both permutations give the same pair. For exchangeable scalar vectors this agrees with \citet[Theorem~12]{ArnoldMolchanovZiegel2020}.

\citet[Theorems~1--3]{AlNajjarUhlig2026} use polynomial factorization and finite partitions to identify independent component laws up to permutation. We use bounded test functions to recover their integrals under one common labeling.

\begin{theorem}[Polynomial factorization under independence]
\label{thm:finite-independent}
Suppose that
\(Q=(\mu_1\otimes\cdots\otimes\mu_n)\circ s_n^{-1}\)
for probability measures \(\mu_1,\ldots,\mu_n\) on \(E\), and write \(\mu_i(h):=\int h\,d\mu_i\). For bounded Borel functions \(h_1,\ldots,h_m:E\to\mathbb R\), the observable polynomial satisfies
\begin{align}
\Phi_{Q,\mathbf h}(z_0,\ldots,z_m)
&:=
\int_{E^n_\uparrow}
\prod_{a=1}^n
\left(z_0+\sum_{r=1}^m z_rh_r(y_a)\right)
Q(dy),\label{eq:finite-mixed-polynomial}\\
\Phi_{Q,\mathbf h}(z_0,\ldots,z_m)
&=
\prod_{i=1}^n
\left(z_0+\sum_{r=1}^m z_r\mu_i(h_r)\right).\label{eq:finite-mixed-factorization}
\end{align}
Thus \(Q\) determines the multiset of vectors \((\mu_i(h_1),\ldots,\mu_i(h_m))\), \(1\le i\le n\). If another independent family with laws \(\nu_1,\ldots,\nu_n\) gives the same \(Q\), then \(\mu_i=\nu_{\pi(i)}\) for all \(i\) and a single permutation \(\pi\).
\end{theorem}

\begin{proof}
Sorting leaves the integrand in \eqref{eq:finite-mixed-polynomial} unchanged, so independence gives \eqref{eq:finite-mixed-factorization}. Unique factorization in \(\mathbb R[z_0,\ldots,z_m]\) determines the linear factors with multiplicity, since the coefficient of \(z_0\) in each is one. For each pair of distinct measures among both families choose a Borel set on which they differ. Applying the factorization to these finitely many indicators matches the measures, including repetitions.
\end{proof}

For scalar coordinates, \citet{Lamy2012} obtains the component cdf values at a single threshold as polynomial roots. The mixed polynomial in the following corollary aligns these values across thresholds.

\begin{corollary}[Root polynomials and permutation branches]
\label{cor:finite-root-branches}
Assume \(k=1\), let
\(Y_1\le\cdots\le Y_n\)
have law \(Q\), and suppose that \(Q\) has the independent representation in Theorem~\ref{thm:finite-independent}. Write \(F_i\) for the cdf of \(\mu_i\), and define
\(N_t:=\sum_{a=1}^n\1_{\{Y_a\le t\}}, \qquad G_j(t):=Q\{Y_j\le t\}.\)
For \(r=1,\ldots,n\), the elementary symmetric functions and the polynomial with roots \(F_i(t)\) satisfy
\begin{gather}
e_r(t)
:=\mathbb E_Q\binom{N_t}{r}
=
\sum_{j=r}^n\binom{j-1}{r-1}G_j(t),\label{eq:finite-elementary-symmetric}\\
\chi_t(u)
:=u^n-e_1(t)u^{n-1}+e_2(t)u^{n-2}
-\cdots+(-1)^ne_n(t)
=
\prod_{i=1}^n\bigl(u-F_i(t)\bigr).\label{eq:finite-root-polynomial}
\end{gather}
For thresholds \(\mathbf t=(t_1,\ldots,t_m)\), take \(h_r=\1_{(-\infty,t_r]}\) and write \(\Phi_{Q,\mathbf t}=\Phi_{Q,\mathbf h}\). Then
\begin{equation}\label{eq:finite-threshold-factorization}
\Phi_{Q,\mathbf t}(z_0,\ldots,z_m)
=
\prod_{i=1}^n
\left(z_0+\sum_{r=1}^m z_rF_i(t_r)\right).
\end{equation}
The factors identify the vectors \((F_i(t_1),\ldots,F_i(t_m))\) up to permutation. Some finite list of rational thresholds \(\mathbf a\) separates all distinct cdfs. Factoring \(\Phi_{Q,(\mathbf a,t)}\) aligns each further value with its cdf. For the ordered roots \(\xi_1(t)\le\cdots\le\xi_n(t)\) of \(\chi_t\), there is a Borel choice of permutations
\begin{equation}\label{eq:finite-permutation-branch}
\Sigma:\mathbb R\longrightarrow\mathfrak S_n,
\qquad
F_i(t)=\xi_{\Sigma(t)(i)}(t).
\end{equation}
It is unique only up to one global relabeling and permutations of equal roots. For \(n=2\), \(\Sigma(t)\) assigns the two roots just as \(\sigma(t)\) does in Section~\ref{subsec:indep-inversion}. The joint law fixes these assignments up to a single global interchange. At a double root the choice is immaterial.
\end{corollary}

\begin{proof}
The quantity \(\binom{N_t}{r}\) counts the \(r\)-subsets of labels whose values are at most \(t\). By independence its expectation is the \(r\)-th elementary symmetric function of the \(F_i(t)\). Grouping the subsets by their last position \(j\) after sorting gives \eqref{eq:finite-elementary-symmetric}, since there are \(\binom{j-1}{r-1}\) choices if \(Y_j\le t\). Vieta's formulas give \eqref{eq:finite-root-polynomial}.

By right-continuity each pair of distinct cdfs differs at some rational threshold. Use one such threshold per pair in \eqref{eq:finite-threshold-factorization}. The resulting vectors distinguish the cdfs even when their values coincide at \(t\). After fixing the labels, choose the first matching permutation in a fixed enumeration. This choice is Borel since it uses finitely many comparisons of Borel functions.
\end{proof}

For the independent representative, put \(\Lambda=\sum_i\mu_i\) and choose Borel versions \(f_i=d\mu_i/d\Lambda\) in \([0,1]\). The canonical conditional weight of a permutation \(\pi\) is
\begin{equation}\label{eq:finite-independent-assignment}
\alpha_y^{\rm ind}(\pi)
=
\frac{\displaystyle\prod_{i=1}^n f_i\bigl((\pi y)_i\bigr)}
{\displaystyle\sum_{\gamma\in\mathfrak S_n}
 \prod_{i=1}^n f_i\bigl((\gamma y)_i\bigr)},
\qquad Q\text{-a.e.}
\end{equation}
The denominator is the permanent of \([f_i(y_j)]\). Under the exchangeable law \(\nu=(\Lambda/n)^{\otimes n}\) we may use uniform conditional permutation weights. The product law has density \(n^n\prod_i f_i(x_i)\) relative to \(\nu\). Weighting the permutations by this density gives \eqref{eq:finite-independent-assignment}, with equal shares for the \(|G_y|\) copies of each tied arrangement. Where the denominator vanishes every labeling has density zero, so this set has \(Q\)-probability zero. There we use uniform weights. \citet[eq.~(5)]{BerrettEtAl2020} use the same weights for fixed covariates. For \(n=2\) and \(w<z\), the orientation probability, where defined, is
\(\rho(w,z)=f_1(w)f_2(z)/[f_1(w)f_2(z)+f_1(z)f_2(w)]\).

\begin{remark}[Scope of the extension]\label{rem:finite-scope}
Independence is between vectors, allowing dependence within each vector. Recovery assumes an independent representative exists. The proof gives no finite rule to certify that chosen thresholds separate all distinct cdfs. For general \(n\) we do not treat the existence test, compatibility of prescribed order-statistic marginals, sharp marginal bounds and finite-sample inference.
\end{remark}

\newpage
\section{CONCLUSION}\label{sec:conclusion}

The joint min--max law determines the symmetrized law. Only the conditional orientation remains unknown. An independent representative exists exactly when \(R(x,y)=A(x)A(y)\), and its marginals are unique up to interchange. With separate extrema marginals, the increment condition describes all assignments of the roots that yield cdfs, even with jumps.

Every incompatible law can be detected with at most four consecutive bins, although a fixed partition may miss it. Combining the conditional tests over rational cutpoints gives a consistent test with finite-sample level control. Its power can be limited if the first partition that reveals the incompatibility receives a very small significance level. For \(n\) unlabeled vectors, conditional permutations describe all compatible laws. Independence again gives uniqueness up to relabeling.

\begin{samepage}
\begin{acknowledgments}
Generative AI tools assisted with mathematical analysis, bibliographic checks, and manuscript preparation. The authors take full responsibility for the article's content.
\par
\end{acknowledgments}
\end{samepage}

\end{document}